\documentclass[12pt]{article}
\usepackage{times}
\usepackage[fleqn]{amsmath}
\usepackage{amsfonts,amsthm,amssymb,mathrsfs}
\usepackage{txfonts}
\usepackage{cite}
\usepackage{indentfirst}
\usepackage{color}
\usepackage[colorlinks=true,anchorcolor=blue,filecolor=blue,linkcolor=blue,urlcolor=blue,citecolor=blue]{hyperref}
\hypersetup{pdftitle={A complete solution to the Ozeki-Yamashita problem on k-leaf-connectedness},
            pdfauthor={Guoyan Ao, Ruifang Liu}}
\evensidemargin=\oddsidemargin\topmargin=-1.5cm

\newtheorem{thm}{Theorem}[section]
\newtheorem{prob}{Problem}[section]
\newtheorem{claim}{Claim}
\newtheorem{rem}{Remark}[section]
\newtheorem{lem}{Lemma}[section]
\newtheorem{fact}{Fact}[section]

\begin{document}
\title{A complete solution to the Ozeki-Yamashita problem on $k$-leaf-connectedness\footnote{Supported
by the National Natural Science Foundation of China (No. 12371361),
the Program for Young Talents of Science and Technology in Universities of Inner Mongolia Autonomous Region (No. NJYT25037),
and the Scientific Research Funding Project of Hulunbuir University (No. 2025BSJJ17).}}

\author{{\bf Guoyan Ao$^{a}$}, {\bf Ruifang Liu$^{b}$}\thanks{Corresponding author.
E-mail addresses\enspace aoguoyan@163.com (G. Ao), rf{}liu@zzu.edu.cn (R. Liu).}\\
{\footnotesize $^a$ School of Mathematics and Physics, Hulunbuir University, Hailar, Inner Mongolia 021008, China} \\
{\footnotesize $^b$  School of Mathematics and Statistics, Zhengzhou University, Zhengzhou, Henan 450001, China}\\
}

\date{}
\maketitle
{\flushleft\large\bf Abstract}
The classical theorem of Chv\'{a}tal and Erd\H{o}s asserts that
every $m$-connected graph $G$ satisfying $\alpha(G)\leq m-1$ is Hamilton-connected.
A graph is $k$-leaf-connected if every set of $k$ vertices is the leaf set of a spanning tree,
so the case $k=2$ is precisely Hamilton-connectedness. In their survey on spanning trees, Ozeki and Yamashita raised the fundamental problem
of finding a sufficient condition for $k$-leaf-connectedness in terms of connectivity
and independence number. We resolve this problem by proving that the Chv\'{a}tal-Erd\H{o}s bound remains optimal
throughout the full range $2\leq k\leq m-1$.
Specifically, every $m$-connected graph $G$ with $\alpha(G)\leq m-1$ is $k$-leaf-connected
for every $k$ in this range. More strongly, for any prescribed set $S\subseteq V(G)$ of $k$ vertices in an $m$-connected
graph $G$, the weaker condition $\alpha(G-S)\leq m-1$ already guarantees a spanning tree
with leaf set exactly $S$. This bound is also sharp for each such $k$.



\section{Introduction}

All graphs considered here are finite, simple and undirected.
We write $V(G)$ and $E(G)$ for the vertex set and edge set of a graph $G$,
respectively, and let $n=|V(G)|$ and $e(G)=|E(G)|$.
Write $d_G(v)$ for the degree of $v$ and $\delta(G)$ for the minimum degree of $G$.
For a tree $T$, let $L(T)$ denote its set of leaves.
Given $S\subseteq V(G)$, we say that $G$ is \emph{$S$-leaf-connected} if it has
a spanning tree $T$ with $L(T)=S$.
For an integer $k$ with $2\leq k<n$, a graph $G$ is \emph{$k$-leaf-connected}
if it is $S$-leaf-connected for every $k$-element set $S\subseteq V(G)$.
A graph is \emph{Hamilton-connected} if every two distinct vertices are the
endvertices of a Hamilton path.
Thus a graph of order at least three is $2$-leaf-connected if and only if it is
Hamilton-connected.

For $X\subseteq V(G)$, let $G[X]$ denote the subgraph of $G$
induced by $X$. For any set $X$, write $G-X=G[V(G)\setminus X]$.
A set $X\subseteq V(G)$ is called a \emph{vertex cut} of $G$
if $G-X$ is disconnected.
For a positive integer $m$, a connected graph $G$ of order $n\geq m+1$
is called \emph{$m$-connected} if every vertex cut of $G$ has cardinality
at least $m$.
Gurgel and Wakabayashi~\cite{Gurgel1986} showed that every $k$-leaf-connected
graph of order at least $k+2$ is $(k+1)$-connected.
This explains the restriction $m\geq k+1$ in the results below.

Gurgel and Wakabayashi~\cite{Gurgel1986} gave the following
sufficient condition for $k$-leaf-connectedness in terms of
the size of a graph.

\begin{thm}[Gurgel and Wakabayashi {\cite{Gurgel1986}}]\label{thm:edge}
Let $G$ be a connected graph of order $n$ with $\delta(G)\geq k+1$, where
$2\leq k\leq n-4$. If $e(G)\geq\binom{n-1}{2}+k+1$, then $G$ is $k$-leaf-connected.
\end{thm}

Ao et al.~\cite{Ao2022} lowered the bound in Theorem~\ref{thm:edge} to $\binom{n-2}{2}+2k+2$
and determined the exceptional graphs.
For $n\geq k+17$, Ma et al.~\cite{Ma2023} lowered it further to
$\binom{n-3}{2}+3k+5$, with exceptions described in terms of the $(n+k-1)$-closure of $G$.
Wu, Xue and Kang~\cite{Wu2023} obtained sufficient conditions in terms of
clique counts and spectral radii.

Gurgel and Wakabayashi~\cite{Gurgel1986} proved that a graph $G$ of order $n$
is $k$-leaf-connected if $d_G(u)+d_G(v)\geq n+k-1$ for every pair of nonadjacent
vertices $u$ and $v$.
Egawa et al.~\cite{Egawa2008} showed that if $G$ is $(k+1)$-connected,
then $n+k-1$ can be replaced by $n+1$.

Chv\'atal and Erd\H{o}s~\cite{Chvatal1972} established the following
sufficient condition for Hamilton-connectedness in terms of the connectivity
and independence number $\alpha(G)$ of $G$.

\begin{thm}[Chv\'atal and Erd\H{o}s~\cite{Chvatal1972}]\label{thm:HC}
Let $G$ be an $m$-connected graph with $m\geq 2$.
If $\alpha(G)\leq m-1$, then $G$ is Hamilton-connected.
\end{thm}

In their survey, Ozeki and Yamashita~\cite{Ozeki2011} suggested extending
Theorem~\ref{thm:HC} to $k$-leaf-connectedness.
We ask how large $\alpha(G)$ can be in such an extension.

\begin{prob}\label{pro}
Given integers $m$ and $k$ with $2\leq k\leq m-1$, what is the largest integer $a$
such that every
$m$-connected graph $G$ with $\alpha(G)\leq a$ is $k$-leaf-connected?
\end{prob}

Su et al.~\cite{Su2026} proved that $\alpha(G)\leq m-k+1$ suffices.
We prove that the answer to Problem~\ref{pro} is $m-1$ for every $2\leq k\leq m-1$.
For $k\geq 3$, this raises the bound of Su et al. by $k-2$.
In fact, we prove the following stronger result in terms of
the independence number of $G-S$ for a prescribed leaf set $S$.

\begin{thm}\label{thm:fixed}
Let $G$ be an $m$-connected graph and let $S\subseteq V(G)$ with $|S|=k$,
where $2\leq k\leq m-1$. If $\alpha(G-S)\leq m-1$, then $G$ is $S$-leaf-connected.
\end{thm}

\begin{rem}\label{rem:sharp}
The bound on $\alpha(G-S)$ in Theorem~\ref{thm:fixed} is sharp for every
pair $(m,k)$ with $2\leq k\leq m-1$.
To see this, let $G=K_m\vee mK_1$ be the join of a clique $K_m$ of order $m$
and an independent set $I$ of size $m$.
Deleting fewer than $m$ vertices leaves at least one vertex of $K_m$ adjacent
to every other remaining vertex, so $G$ is $m$-connected.
Choose any $k$-element set $S\subseteq V(K_m)$.
Since $I$ remains intact and every vertex of $K_m$ is adjacent to all other
vertices of $G$, we have $\alpha(G-S)=\alpha(G)=m$.
If $G$ had a spanning tree $T$ with $L(T)=S$, then every vertex of $I$
would have degree at least two in $T$, as $I\cap S=\emptyset$.
Since $I$ is independent, each edge of $T$ is incident with at most one vertex of $I$.
It follows that
\[
   2m-1=|E(T)|\geq\sum_{v\in I}d_T(v)\geq 2m,
\]
a contradiction. Thus the condition $\alpha(G-S)\leq m-1$ cannot be
relaxed to $\alpha(G-S)\leq m$.
\end{rem}

\begin{samepage}
Applying Theorem~\ref{thm:fixed} to all $k$-element sets yields the following result.

\begin{thm}\label{thm:main}
Let $G$ be an $m$-connected graph and let $k$ be an integer with $2\leq k\leq m-1$.
If $\alpha(G)\leq m-1$, then $G$ is $k$-leaf-connected.
\end{thm}
\end{samepage}

The same example shows that the bound in Theorem~\ref{thm:main} is sharp.
Indeed, the graph in Remark~\ref{rem:sharp} has $\alpha(G)=m$ and fails
to be $k$-leaf-connected because the chosen set $S$ cannot be the leaf set
of any spanning tree of $G$.

\section{Preliminaries}\label{sec:pre}

For two disjoint subsets $X,Y\subseteq V(G)$, let $E(X,Y)$
denote the set of edges of $G$ joining $X$ and $Y$.
Write $N_G(v)$ for the set of neighbors of a vertex $v$ in $G$.
For $X\subseteq V(G)$, let $N_G(X)=\cup_{x\in X}N_G(x)$ and denote
the \emph{external neighborhood} of $X$ by $\partial_G(X)=N_G(X)\setminus X$.
By convention, $\alpha(\emptyset)=0$ and a single vertex $u$
is a trivial $(u,u)$-path.

\begin{lem}[Hall~\cite{Hall1935}]\label{lem:Hall}
Let $G$ be a bipartite graph with bipartition $(X,Y)$.
Then $G$ has a matching saturating $X$ if and only if $|N_G(A)|\geq |A|$
for every $A\subseteq X$.
\end{lem}

\begin{lem}[Liu, Yang and Zeng {\cite{Liu2026}}]\label{lem:end}
Let $G$ be a graph on at least two vertices, and let $u\in V(G)$ be an endvertex
of a Hamilton path of $G$. Let $U$ be the set of vertices $v$ such that $G$ has
a Hamilton $(u,v)$-path. Then there exists a nonempty set
$X\subseteq U$ such that $|\partial_G(X)|\leq\alpha(G[U])$.
\end{lem}

Let $G$ be an $m$-connected graph,
let $S\subsetneq V(G)$ and let $H=G-S$.
For each $X\subseteq V(H)$, we write
\[
   N_S(X)=N_G(X)\cap S,\qquad a(X)=|\partial_H(X)|,\qquad b(X)=|N_S(X)|.
\]
If $X=V(F)$ for some subgraph $F$ of $H$, we write
$N_S(F)$, $\partial_G(F)$, $\partial_H(F)$, $a(F)$
and $b(F)$ for short.
Let $F$ be a connected induced subgraph of $H$ and let $X^*$
be a nonempty subset of $V(F)$.
Denote by $\mathcal P$ the set of all paths in $F$ with
at least one endvertex in $X^*$.
For $P\in\mathcal P$, let $Q=F-V(P)$.
For each component $C$ of $Q$, write
\[
   N_P(C)=N_F(V(C))\cap V(P).
\]

If $\mathcal P$ contains a Hamilton path of $F$,
let $P$ be any such path.
Otherwise, choose a path $P\in\mathcal P$ and a component
$C$ of $Q$ such that the following conditions hold.
\begin{itemize}
\setlength{\itemsep}{0pt}
\item[\textup{(i)}] $\alpha(Q)$ is as small as possible.
\item[\textup{(ii)}] Among all pairs $(P,C)$ that satisfy
\textup{(i)}, $b(C)$ is as small as possible.
\item[\textup{(iii)}] Among all pairs $(P,C)$ that satisfy
\textup{(i)} and \textup{(ii)}, $|V(C)|$ is as small as possible.
\item[\textup{(iv)}] Among all pairs $(P,C)$ that satisfy
\textup{(i)}--\textup{(iii)}, $|V(P)|$ is as large as possible.
\end{itemize}

\begin{samepage}
\begin{fact}\label{fact:path}
For the path $P$ chosen above, the following statements hold.
\begin{itemize}
\setlength{\itemsep}{0pt}
\item[\textup{(a)}] No path $P'\in\mathcal P$ satisfies $V(P)\subsetneq V(P')$.
\item[\textup{(b)}] If $P'\in\mathcal P$ is a $(u,v)$-path
with $V(P')=V(P)$ and $u\in X^*$, then $v$ has no~neighbor~in~$Q$.
\item[\textup{(c)}] For every component $C^*$ of $Q$,
$m-b(C^*)\leq a(C^*)\leq a(F)+|N_P(C^*)|$.
\end{itemize}
\end{fact}
\end{samepage}

\begin{proof}
If $Q=\emptyset$, then $V(P)=V(F)$ and all three assertions follow immediately.
Hence we may assume that $Q\neq\emptyset$.

\textup{(a)} Suppose that $V(P)\subsetneq V(P')$ for some
$P'\in\mathcal P$. Let $Q'=F-V(P')$.
Since $Q'$ is an induced subgraph of $Q$, we have
$\alpha(Q')\leq\alpha(Q)$.
On the other hand, \textup{(i)} gives
$\alpha(Q)\leq\alpha(Q')$.
Thus $\alpha(Q')=\alpha(Q)$.
We claim that $Q'$ contains at least one vertex of $C$.
Otherwise, $Q'$ is an induced subgraph of $Q-V(C)$.
Hence
\[
\alpha(Q')\leq\alpha(Q-V(C))=\alpha(Q)-\alpha(C)<\alpha(Q),
\]
a contradiction.
Let $v\in V(Q')\cap V(C)$ and let $C'$ be the component
of $Q'$ that contains $v$.
Since $Q'$ is an induced subgraph of $Q$, we have
$V(C')\subseteq V(C)$.
Hence $b(C')\leq b(C)$ and $|V(C')|\leq |V(C)|$.
By \textup{(ii)}, we have $b(C')=b(C)$.
It follows from \textup{(iii)} that $|V(C')|=|V(C)|$.
Thus $(P',C')$ also satisfies \textup{(i)}--\textup{(iii)}.
However, $|V(P')|>|V(P)|$, which contradicts \textup{(iv)}.

\textup{(b)} Suppose that $v$ has a neighbor $w$ in $Q$.
Since $u\in X^*$, we have $P'+vw\in\mathcal P$.
Moreover, $V(P)\subsetneq V(P'+vw)$, which contradicts
\textup{(a)}.

\textup{(c)} Let $C^*$ be any component of $Q$ and let $u$ and $v$
be the endvertices of $P$ with $u\in X^*$.
By \textup{(b)}, $v$ has no neighbor in $C^*$.
Hence $\partial_G(C^*)$ is a vertex cut of $G$.
Since $H=G-S$, $\partial_G(C^*)$ is the disjoint union
of $\partial_H(C^*)$ and $N_S(C^*)$.
By the $m$-connectivity of $G$, we have
\[
   m\leq |\partial_G(C^*)|=a(C^*)+b(C^*).
\]
Since $F$ is an induced subgraph of $H$ and $C^*$ is a
component of $F-V(P)$, we have
$\partial_H(C^*)\subseteq\partial_H(F)\cup N_P(C^*)$.
Hence $a(C^*)\leq a(F)+|N_P(C^*)|$.
\end{proof}

Let $x_0$ and $y_0$ be the endvertices of $P$ with $x_0\in X^*$.
Orient $P$ from $x_0$ to $y_0$.
For $u,v\in V(P)$ with $u$ preceding $v$ on $P$, let
$u\overrightarrow{P}v$ denote the subpath of $P$ from $u$ to $v$
and $v\overleftarrow{P}u$ its reverse.
For each $u\in V(P)$, both $u\overrightarrow{P}u$ and
$u\overleftarrow{P}u$ denote the trivial $(u,u)$-path.
For each $u\in V(P)\setminus\{y_0\}$, let $u^+$ denote
the successor of $u$ on $P$.

The following two lemmas give lower bounds on $\alpha(F)$.
To prove the first lemma, we follow the argument of
O, West and Wu~\cite[proof of Theorem~2.2]{O2011}.

\begin{lem}\label{lem:gaps}
Let $(P,C)$ be a pair chosen according to
\textup{(i)}--\textup{(iv)} and let $Q=F-V(P)$. Then
\[
   \alpha(F)\geq\alpha(Q)+|N_P(C)|-1.
\]
\end{lem}

\begin{proof}
Let $u_1,\ldots,u_h$ be the vertices of $N_P(C)$
in order along $P$.
Since $F$ is connected, we have $h=|N_P(C)|\geq 1$.
If $h=1$, then
\[
   \alpha(F)\geq\alpha(Q)=\alpha(Q)+|N_P(C)|-1,
\]
since $Q$ is an induced subgraph of $F$.
Next, we assume that $h\geq 2$.

For each $1\leq i<h$, let $W_i$ be the set of internal
vertices of $u_i\overrightarrow{P}u_{i+1}$.
Clearly, $E(W_i,V(C))=\emptyset$.
Since $C$ is connected and $u_i,u_{i+1}\in N_P(C)$,
there exists a $(u_i,u_{i+1})$-path $R_i$ in $F$
with at least one internal vertex and all its
internal vertices in $C$.
Let $P_i$ be the path obtained from $P$ by replacing
$u_i\overrightarrow{P}u_{i+1}$ with $R_i$.
Since $P_i$ is an $(x_0,y_0)$-path and $x_0\in X^*$,
we have $P_i\in\mathcal P$.
Moreover, $V(P_i)\cap V(C)\neq\emptyset$ and
$V(P)\setminus W_i\subseteq V(P_i)$.
If $W_i=\emptyset$, then $V(P)\subsetneq V(P_i)$,
which contradicts Fact~\ref{fact:path}\textup{(a)}.
Hence $W_i\neq\emptyset$ for each $1\leq i<h$.

For $Y\subseteq W_1\cup\cdots\cup W_{h-1}$, let
\mbox{$\beta(Y)=\alpha(F[V(Q)\cup Y])$}.

\begin{claim}\label{cl:increase}
If there exists a path $P'\in\mathcal P$ such that
$V(P')\cap V(C)\neq\emptyset$ and $V(P)\setminus Y\subseteq V(P')$,
then $\beta(Y)>\alpha(Q)$.
\end{claim}

\begin{proof}[\normalfont Proof]
Suppose that such a path $P'$ exists but $\beta(Y)\leq\alpha(Q)$.
Let $Q'=F-V(P')$. Since $V(P)\setminus Y\subseteq V(P')$,
we have $V(Q')\subseteq V(Q)\cup Y$.
Hence $Q'$ is an induced subgraph of $F[V(Q)\cup Y]$.
By \textup{(i)} and the definition of $\beta(Y)$, we have
$\alpha(Q)\leq\alpha(Q')\leq\beta(Y)\leq\alpha(Q)$.
Thus $\alpha(Q')=\beta(Y)=\alpha(Q)$.
Since $C$ is a component of $Q$ and $E(Y,V(C))=\emptyset$,
$C$ is also a component of $F[V(Q)\cup Y]$.
If $V(C)\subseteq V(P')$, then
\[
   \alpha(Q')\leq\beta(Y)-\alpha(C)<\alpha(Q),
\]
a contradiction.
Thus $V(C)\setminus V(P')\neq\emptyset$.
Let $C'$ be a component of $C-V(P')$.
Then $C'$ is also a component of $Q'$ with
$V(C')\subsetneq V(C)$.
Hence $b(C')\leq b(C)$.
By \textup{(ii)}, we have $b(C')=b(C)$.
However, $|V(C')|<|V(C)|$, which contradicts
\textup{(iii)}.
\end{proof}

By Claim~\ref{cl:increase}, $\beta(W_i)>\alpha(Q)$ for each $1\leq i<h$.
For each $1\leq i<h$, let $w_i$ be the first vertex
$v\in W_i$ along $P$ such that
$\beta(V(u_i\overrightarrow{P}v)\setminus\{u_i\})>\alpha(Q)$.
Let $Z_i=V(u_i\overrightarrow{P}w_i)\setminus\{u_i\}$.
By the choice of $w_i$, we have
\begin{equation}\label{eq:first}
   \beta(Z_i)=\alpha(Q)+1,\qquad
   \beta(Z_i\setminus\{w_i\})=\alpha(Q).
\end{equation}

\begin{claim}\label{cl:separation}
For any $1\leq i<j<h$, we have $E(Z_i,Z_j)=\emptyset$.
Moreover, each component of $Q$ has neighbors in at most
one of the sets $Z_1,\ldots,Z_{h-1}$.
\end{claim}

\begin{proof}[\normalfont Proof]
Suppose that for some $1\leq i<j<h$,
either $E(Z_i,Z_j)\neq\emptyset$ or some component of $Q$
has neighbors in both $Z_i$ and $Z_j$.
In either case, there exists an $(x,y)$-path $R$ in $F$
with $x\in Z_i$, $y\in Z_j$ and
$V(R)\setminus\{x,y\}\subseteq V(Q)$.
Among all such paths, choose $R$ such that $x$ occurs
as early as possible on $P$.
Let
\[
   Y_i=V(u_i\overrightarrow{P}x)\setminus\{u_i,x\},\qquad
   Y_j=V(u_j\overrightarrow{P}y)\setminus\{u_j,y\}.
\]

Let $Q_1$ be the union of all components of $Q$ with a neighbor
in $Y_i$, and let $Q_2=Q-V(Q_1)$.
By the choice of \(x\), we have \(E(Y_i,Z_j)=\emptyset\). Moreover, no component of \(Q\) has neighbors in both \(Y_i\) and \(Z_j\), since otherwise there would exist a path from a vertex of \(Y_i\) to a vertex of \(Z_j\) with all its internal vertices in \(Q\), contradicting the choice of \(x\). Hence \(E(V(Q_1),Z_j)=\emptyset\). Clearly, $E(V(Q_2),Y_i)=\emptyset$.
Since $Y_j\subseteq Z_j$, we have
$E(V(Q_1)\cup Y_i,V(Q_2)\cup Y_j)=\emptyset$.
By \eqref{eq:first}, $\beta(Y_i)=\beta(Y_j)=\alpha(Q)$.
Since $\alpha(Q)=\alpha(Q_1)+\alpha(Q_2)$, we obtain
\begin{align*}
   \beta(Y_i\cup Y_j)
   &=\alpha(F[V(Q_1)\cup Y_i])+\alpha(F[V(Q_2)\cup Y_j])\\
   &=\bigl(\beta(Y_i)-\alpha(Q_2)\bigr)
     +\bigl(\beta(Y_j)-\alpha(Q_1)\bigr)\\
   &=\beta(Y_i)+\beta(Y_j)-\alpha(Q)=\alpha(Q).
\end{align*}

Since $C$ is a component of $Q$ and neither $x$ nor $y$
has a neighbor in $C$, we have $V(R)\cap V(C)=\emptyset$.
Let $R'$ be a $(u_i,u_j)$-path in $F$ with at least
one internal vertex and all its internal vertices in $C$.
Note that $u_i,x,u_j,y$ occur in this order on $P$
and that $R$ and $R'$ are vertex-disjoint.
Let
\[
   P'=x_0\overrightarrow{P}u_i\,R'\,
   u_j\overleftarrow{P}x\,R\,y\overrightarrow{P}y_0.
\]
Since $x_0\in X^*$, we have $P'\in\mathcal P$.
Moreover, $V(P')\cap V(C)\neq\emptyset$ and
$V(P)\setminus(Y_i\cup Y_j)\subseteq V(P')$.
By Claim~\ref{cl:increase},
$\beta(Y_i\cup Y_j)>\alpha(Q)$, a contradiction.
\end{proof}

By Claim~\ref{cl:separation}, the sets $Z_1,\ldots,Z_{h-1}$
lie in distinct components of
$F[V(Q)\cup Z_1\cup\cdots\cup Z_{h-1}]$.
By \eqref{eq:first}, we obtain
\begin{align*}
   \alpha(F)
   &\geq\beta(Z_1\cup\cdots\cup Z_{h-1})\\
   &=\sum_{i=1}^{h-1}\beta(Z_i)-(h-2)\alpha(Q)\\
   &=(h-1)(\alpha(Q)+1)-(h-2)\alpha(Q)\\
   &=\alpha(Q)+h-1\\
   &=\alpha(Q)+|N_P(C)|-1. \qedhere
\end{align*}
\end{proof}

\begin{lem}\label{lem:succ}
Let $P$ be chosen as above and let $C_1,\ldots,C_t$ be distinct components
of $Q$, where $t\geq 1$. For each $1\leq i\leq t$,
\[
   \alpha(F)\geq\sum_{j=1}^t\alpha(C_j)+|N_P(C_i)|-(t-1).
\]
\end{lem}

\begin{proof}
For each $1\leq j\leq t$, let $N_j=N_P(C_j)$.
Fix $1\leq i\leq t$.
Since $x_0\in X^*$, $y_0$ has no neighbor in $Q$ by
Fact~\ref{fact:path}\textup{(b)}.
Thus every $u\in N_i$ has a successor $u^+$ on $P$.
Let $N_i^+=\{u^+\mid u\in N_i\}$.
Then $N_i^+\subseteq V(P)$ and $|N_i^+|=|N_i|=|N_P(C_i)|$.
If $u^+\in N_i$ for some $u\in N_i$, then we can replace
the edge $uu^+$ by a $(u,u^+)$-path through $C_i$,
which contradicts Fact~\ref{fact:path}\textup{(a)}.
Hence $N_i^+\cap N_i=\emptyset$.

We claim that $N_i^+$ is an independent set and that
$|N_i^+\cap N_j|\leq 1$ for each $j\neq i$.
Suppose, to the contrary, that there exist distinct vertices
$u,v\in N_i$ such that either $u^+v^+\in E(F)$ or
$\{u^+,v^+\}\subseteq N_j$ for some $j\neq i$.
Without loss of generality, assume that $u$ precedes $v$ on $P$.
Since $N_i^+\cap N_i=\emptyset$, the vertices
$u,u^+,v,v^+$ occur in this order on $P$.
Let $R_1$ be a $(u,v)$-path with at least one internal
vertex and all its internal vertices in $C_i$.
If $u^+v^+\in E(F)$, let $R_2=u^+v^+$.
Otherwise, let $R_2$ be a $(u^+,v^+)$-path with all
its internal vertices in $C_j$.
Let
\[
   P'=x_0\overrightarrow{P}u\,R_1\,
   v\overleftarrow{P}u^+\,R_2\,v^+\overrightarrow{P}y_0.
\]
Since $x_0\in X^*$, we have $P'\in\mathcal P$.
However, $V(P)\subsetneq V(P')$, which contradicts
Fact~\ref{fact:path}\textup{(a)}.

Let $I_0=N_i^+\setminus(N_1\cup\cdots\cup N_t)$.
Recall that $N_i^+\cap N_i=\emptyset$.
By the claim, $I_0$ is an independent set with
$|I_0|\geq |N_P(C_i)|-(t-1)$.
For each $1\leq j\leq t$, let $I_j$ be a maximum
independent set of $C_j$.
By the definition of $I_0$, no vertex of $I_0$ has
a neighbor in any of $C_1,\ldots,C_t$.
Hence $I_0\cup I_1\cup\cdots\cup I_t$ is an independent
set of $F$. Therefore,
\begin{align*}
   \alpha(F)
   &\geq |I_0|+\sum_{j=1}^t|I_j|\\
   &=|I_0|+\sum_{j=1}^t\alpha(C_j)\\
   &\geq\sum_{j=1}^t\alpha(C_j)+|N_P(C_i)|-(t-1).
   \qedhere
\end{align*}
\end{proof}

\section{Proofs of Theorems~\ref{thm:fixed} and~\ref{thm:main}}\label{sec:proof}

\begin{proof}[\normalfont\bfseries Proof of Theorem~\ref{thm:fixed}]
Let $H=G-S$. Since $G$ is $m$-connected and $|S|=k<m$,
$H$ is connected and $|V(H)|=n-k\geq 2$.
Moreover, each vertex of $S$ has a neighbor in $H$,
since $\delta(G)\geq m>k-1$.

Suppose first that $H$ has a Hamilton path.
Fix an endvertex $u$ of such a path and let $U$ be the set of all
vertices $v$ such that $H$ has a Hamilton $(u,v)$-path.
By Lemma~\ref{lem:end}, there exists a nonempty set
$X\subseteq U$ such that
\[
   a(X)=|\partial_H(X)|\leq\alpha(H[U])
   \leq\alpha(H)\leq m-1.
\]
If $N_S(X)=\emptyset$, then $\partial_H(X)$ is a vertex cut of $G$.
Since $G$ is $m$-connected, we have $a(X)\geq m$, a contradiction.
Thus some $s\in S$ has a neighbor in $X\subseteq U$.
It follows that $H'=G[V(H)\cup\{s\}]$ has a Hamilton
$(s,u)$-path.

Let $U'$ be the set of all vertices $v$ such that $H'$ has
a Hamilton $(s,v)$-path.
Since $U'\subseteq V(H)$, we have $H'[U']=H[U']$.
By Lemma~\ref{lem:end}, there exists a nonempty set
$X'\subseteq U'$ such that
\[
   |\partial_{H'}(X')|\leq\alpha(H'[U'])
   \leq\alpha(H)\leq m-1.
\]
If $N_S(X')\subseteq\{s\}$, then
$\partial_G(X')=\partial_{H'}(X')$.
Since $S\setminus\{s\}\neq\emptyset$, $\partial_G(X')$
is a vertex cut of $G$.
Hence $|\partial_{H'}(X')|\geq m$, a contradiction.
Thus some $s'\in S\setminus\{s\}$ has a neighbor in
$X'\subseteq U'$.
It follows that $G[V(H)\cup\{s,s'\}]$ has a Hamilton
$(s,s')$-path.
Add to this path one edge from each vertex of
$S\setminus\{s,s'\}$ to a neighbor in $H$.
This yields a spanning tree $T$ of $G$ with $L(T)=S$.

Suppose now that $H$ has no Hamilton path.
Choose $P_0$ as in Section~\ref{sec:pre} with $F=H$
and $X^*=V(H)$, and let $A_0=V(P_0)$.
Then $H-A_0\neq\emptyset$.
Since $H$ is connected, there exists an edge $xw$ of $H$ with
$x\in A_0$ and $w\notin A_0$.
Note that $X^*=V(H)$.
By Fact~\ref{fact:path}\textup{(b)}, no endvertex of any
Hamilton path of $H[A_0]$ has a neighbor in $H-A_0$.
Thus $x$ is an internal vertex of every Hamilton path of
$H[A_0]$ and $|A_0|\geq 3$.

If $H[A_0]$ has a Hamilton cycle, then $x$ is an endvertex
of some Hamilton path of $H[A_0]$, a contradiction.
For each endvertex $u$ of some Hamilton path of $H[A_0]$,
let $U(u)$ be the set of all vertices $v$ such that
$H[A_0]$ has a Hamilton $(u,v)$-path.
Since $|A_0|\geq 3$ and $H[A_0]$ has no Hamilton cycle,
the two endvertices of any Hamilton path of $H[A_0]$
are nonadjacent. Hence
\begin{equation}\label{eq:ends}
   N_H(u)\cap U(u)=\emptyset.
\end{equation}

Let $J_1$ be any component of $H-A_0$.
Since $H$ is connected, $N_H(A_0)\cap V(J_1)\neq\emptyset$.
If $J_1$ has a Hamilton path with at least one endvertex
adjacent to a vertex of $A_0$, let $P_1$ be any such path.
Otherwise, choose a path $P_1$ and a component of $J_1-V(P_1)$
according to \textup{(i)}--\textup{(iv)} in Section~\ref{sec:pre}
with $F=J_1$ and $X^*=N_H(A_0)\cap V(J_1)$.
In either case, let $A_1=V(P_1)$.

If $A_0\cup A_1=V(H)$, let $\ell=1$.
Otherwise, let $J_2$ be any component of $H-(A_0\cup A_1)$.
Since $H$ is connected,
$N_H(A_0\cup A_1)\cap V(J_2)\neq\emptyset$.
Choose $P_2$ in the same way as $P_1$, with $F=J_2$
and $X^*=N_H(A_0\cup A_1)\cap V(J_2)$.
Let $A_2=V(P_2)$.

We continue the construction inductively.
Let $i\geq 3$ and suppose that $P_1,\ldots,P_{i-1}$
have been chosen as above, with $A_j=V(P_j)$
for $1\leq j<i$.
If $A_0\cup\cdots\cup A_{i-1}=V(H)$, the construction
is complete and we let $\ell=i-1$.
Otherwise, let $J_i$ be any component of
$H-(A_0\cup\cdots\cup A_{i-1})$.
Since $H$ is connected,
$N_H(A_0\cup\cdots\cup A_{i-1})\cap V(J_i)\neq\emptyset$.
Choose $P_i$ in the same way as $P_1$, with $F=J_i$
and $X^*=N_H(A_0\cup\cdots\cup A_{i-1})\cap V(J_i)$.
Let $A_i=V(P_i)$.

Thus $A_0,\ldots,A_\ell$ form a partition of $V(H)$
for some $\ell\geq 1$.
By the choice of $J_i$ and the connectedness of $H$,
for each $1\leq i\leq\ell$, we have
\begin{equation}\label{eq:earlier}
   \emptyset\neq\partial_H(J_i)
   \subseteq A_0\cup\cdots\cup A_{i-1}.
\end{equation}

For each $1\leq i\leq\ell$, let $U_i$ be the set of all
vertices $u\in A_i$ such that $H[A_i]$ has a Hamilton
$(v,u)$-path for some vertex $v$ with a neighbor in
$H-V(J_i)$.
By the choice of $P_i$, $U_i\neq\emptyset$.
It follows from Fact~\ref{fact:path}\textup{(b)} that
no vertex of $U_i$ has a neighbor in $J_i-A_i$.
Together with \eqref{eq:earlier}, this gives
\[
   N_H(U_i)\setminus A_i
   =N_H(U_i)\setminus V(J_i)
   \subseteq\partial_H(J_i)
   \subseteq A_0\cup\cdots\cup A_{i-1}.
\]
Hence $N_H(U_i)\cap A_j=\emptyset$ for
$1\leq i<j\leq\ell$.
Since $U_j\subseteq A_j$, we have $E(U_i,U_j)=\emptyset$.

\begin{claim}\label{cl:main}
For each endvertex $u$ of some Hamilton path of $H[A_0]$,
we have $b(U(u))\geq\ell+2$.
In particular, $\ell\leq k-2$.
\end{claim}

\begin{proof}[\normalfont Proof]
Fix such an endvertex $u$.
By \eqref{eq:ends}, $u$ has no neighbor in $U(u)$.
By Fact~\ref{fact:path}\textup{(b)}, no vertex of $\{u\}\cup U(u)$
has a neighbor in $H-A_0$.
Since $E(U_i,U_j)=\emptyset$ for $i\neq j$, the addition
of $u$ and one vertex from each $U_i$ to a maximum
independent set of $H[U(u)]$ yields an independent set of $H$.
Note that $\alpha(H[U(u)])\geq 1$. Hence
\begin{equation}\label{eq:count}
   \ell+2\leq\alpha(H[U(u)])+\ell+1\leq\alpha(H)\leq m-1.
\end{equation}

By Lemma~\ref{lem:end}, there exists a nonempty set $X\subseteq U(u)$
such that $a(X)=|\partial_{H[A_0]}(X)|\leq\alpha(H[U(u)])\leq m-\ell-2$.
Since $u\notin X\cup N_G(X)$, $\partial_G(X)$ is a vertex cut of $G$.
The $m$-connectivity of $G$ gives
$m\leq|\partial_G(X)|=a(X)+b(X)$.
Hence
\[
   b(U(u))\geq b(X)\geq m-a(X)\geq\ell+2.
\]
Since $b(U(u))\leq |S|=k$, we have $\ell\leq k-2$.
\end{proof}

Let $I$ be any nonempty subset of $\{1,\ldots,\ell\}$
and let $U_I=\cup_{i\in I}U_i$.

\begin{claim}\label{cl:Hall}
$b(U_I)\geq |I|$.
\end{claim}

\begin{proof}[\normalfont Proof]
Suppose, to the contrary, that $b(U_I)<|I|$.
By Claim~\ref{cl:main}, we have
$|N_S(U_I)|=b(U_I)<|I|\leq\ell\leq k-2<|S|$.
Hence $N_S(U_I)\subsetneq S$.

Let $i\in I$ be arbitrary. By the choice of $P_i$, at least one
endvertex $v$ of $P_i$ belongs to
$X^*=N_H(A_0\cup\cdots\cup A_{i-1})\cap V(J_i)$.
Thus $v$ has a neighbor in $H-V(J_i)$.
By the definition of $U_i$, we have $u\in U_i$ for
every Hamilton $(v,u)$-path of $H[A_i]$.
If $|A_i|\geq 2$, we apply Lemma~\ref{lem:end} to
$H[A_i]$ with fixed endvertex $v$.
If $|A_i|=1$, then $U_i=A_i$ and we take $X_i=A_i$.
In either case, we obtain a nonempty set $X_i\subseteq U_i$
such that $|\partial_{H[A_i]}(X_i)|\leq\alpha(H[U_i])$.

Since $X_i\subseteq U_i\subseteq U_I$, we have
$N_S(X_i)\subseteq N_S(U_I)\subsetneq S$.
Hence $\partial_G(X_i)$ is a vertex cut of $G$.
The $m$-connectivity of $G$ gives
$m\leq|\partial_G(X_i)|=a(X_i)+b(X_i)$.
Hence $a(X_i)\geq m-b(X_i)\geq m-b(U_I)\geq m-|I|+1$.
Recall that no vertex of $U_i$ has a neighbor in $J_i-A_i$.
Thus
\begin{align*}
   \partial_H(X_i)
   &=\partial_{H[A_i]}(X_i)\cup
   \bigl(\partial_H(X_i)\setminus V(J_i)\bigr)\\
   &\subseteq\partial_{H[A_i]}(X_i)\cup
   \bigl(\partial_H(U_i)\setminus V(J_i)\bigr).
\end{align*}
It follows that
\begin{equation}\label{eq:lower}
\begin{aligned}
   m-|I|+1
   &\leq a(X_i)\\
   &\leq |\partial_{H[A_i]}(X_i)|
   +|\partial_H(U_i)\setminus V(J_i)|\\
   &\leq \alpha(H[U_i])
   +|\partial_H(U_i)\setminus V(J_i)|\\
   &\leq \alpha(H[U_i])+a(J_i),
\end{aligned}
\end{equation}
where the last inequality follows from
$\partial_H(U_i)\setminus V(J_i)\subseteq\partial_H(J_i)$.

Let $J_0=H$. For each $F\in\{J_0,\ldots,J_\ell\}$, let
$p(F)=|\{i\in I\mid A_i\subseteq V(F)\}|$.
Consider all graphs $F\in\{J_0,\ldots,J_\ell\}$ such that
\begin{equation}\label{eq:min}
   p(F)\geq 1\qquad\text{and}\qquad
   \alpha(F)+a(F)+|I|-p(F)\leq m-1.
\end{equation}
Since $p(H)=|I|\geq 1$, $a(H)=0$ and $\alpha(H)\leq m-1$,
$J_0=H$ satisfies \eqref{eq:min}.
Let $J_h$ be a graph of minimum order among all such graphs.

Recall that $E(U_i,U_j)=\emptyset$ for any distinct
$i,j\in\{1,\ldots,\ell\}$.
For each $i\in I$, there are exactly $p(J_i)-1$ indices
$j\in I\setminus\{i\}$ such that $A_j\subseteq V(J_i)$,
since $A_i\subseteq V(J_i)$.
For each such $j$, choose one vertex from $U_j\subseteq A_j$.
These vertices are pairwise nonadjacent and none has a neighbor in $U_i$.
Together with a maximum independent set of $H[U_i]$, they form
an independent set in $J_i$.
Thus
\begin{equation}\label{eq:ind}
   \alpha(J_i)\geq\alpha(H[U_i])+p(J_i)-1.
\end{equation}
By \eqref{eq:lower}, we have
\[
\alpha(J_i)+a(J_i)+|I|-p(J_i)\geq\alpha(H[U_i])+a(J_i)+|I|-1\geq m.
\]
Thus no $J_i$ with $i\in I$ satisfies \eqref{eq:min}.
Since $J_h$ satisfies \eqref{eq:min}, we have $h\notin I$.

Let $Q=J_h-A_h$.
By the choice of $J_h$, each component of $Q$ is also
a component of $H-(A_0\cup\cdots\cup A_h)$.
Note that $A_i=V(P_i)\subseteq V(J_i)$ for each
$h<i\leq\ell$.
Hence every component of $H-(A_0\cup\cdots\cup A_{i-1})$
except $J_i$ is also a component of
$H-(A_0\cup\cdots\cup A_i)$.
Since $A_0,\ldots,A_\ell$ form a partition of $V(H)$,
each component of $Q$ must be chosen as $J_j$ for some $j>h$.
Let $C_1,\ldots,C_t$ be all the components of $Q$
such that $p(C_i)\geq 1$ for $1\leq i\leq t$.
For each $i\in I$ with $A_i\subseteq V(J_h)$,
we have $A_i\cap A_h=\emptyset$ since $h\notin I$.
Thus $A_i\subseteq V(Q)$.
Since $H[A_i]$ is connected, $A_i$ is contained in
exactly one of $V(C_1),\ldots,V(C_t)$.
Hence $\sum_{j=1}^t p(C_j)=p(J_h)\geq 1$.

For each $1\leq i\leq t$, choose one vertex from each
$U_j$ with $j\in I$ and $A_j\subseteq V(C_i)$.
These $p(C_i)$ vertices are pairwise nonadjacent, so
$\alpha(C_i)\geq p(C_i)$.

\medskip
\noindent\textbf{Case 1.} $\alpha(C_i)\geq p(C_i)+1$ for each $1\leq i\leq t$.\par\nopagebreak

By Lemma~\ref{lem:succ} with $F=J_h$, $P=P_h$
and $i=1$, we have
\begin{align*}
   \alpha(J_h)&\geq\alpha(C_1)+\sum_{i=2}^t\alpha(C_i)+|N_{P_h}(C_1)|-(t-1)\\
            &\geq\alpha(C_1)+\sum_{i=2}^t\bigl(p(C_i)+1\bigr)+|N_{P_h}(C_1)|-(t-1)\\
            &=\alpha(C_1)+p(J_h)-p(C_1)+|N_{P_h}(C_1)|.
\end{align*}
By Fact~\ref{fact:path}\textup{(c)}, we have
$a(C_1)\leq a(J_h)+|N_{P_h}(C_1)|$.
It follows that
\begin{align*}
   &\alpha(C_1)+a(C_1)+|I|-p(C_1)\\
   &\leq\alpha(C_1)+a(J_h)+|N_{P_h}(C_1)|+|I|-p(C_1)\\
   &\leq\alpha(J_h)+a(J_h)+|I|-p(J_h)\\
   &\leq m-1,
\end{align*}
where the last inequality follows from \eqref{eq:min}.
Since $p(C_1)\geq 1$, $C_1$ satisfies \eqref{eq:min}.
However, $|V(C_1)|<|V(J_h)|$, which contradicts the choice of $J_h$.

\medskip
\noindent\textbf{Case 2.} $\alpha(C_i)=p(C_i)$ for some $1\leq i\leq t$.\par\nopagebreak

Without loss of generality, assume that $\alpha(C_1)=p(C_1)$.
Let $C_1=J_j$. Note that
$\emptyset\neq U_j\subseteq A_j\subseteq V(J_j)=V(C_1)$.
Suppose that $j\notin I$. Then $U_j\cap U_I=\emptyset$
and $E(U_j,U_I)=\emptyset$.
Since the $p(C_1)$ vertices chosen above in $C_1$ belong
to $U_I$, they form an independent set in $C_1$ together
with any vertex of $U_j$.
Thus $\alpha(C_1)\geq p(C_1)+1$, a contradiction.
Hence $j\in I$.
Since $U_j\neq\emptyset$, we have $\alpha(H[U_j])\geq 1$.
By \eqref{eq:ind}, we have
$\alpha(H[U_j])\leq\alpha(J_j)-p(J_j)+1
   =\alpha(C_1)-p(C_1)+1=1$.
Hence $H[U_j]$ is complete.

By \eqref{eq:count}, $|I|\leq\ell\leq m-3$.
Since $\alpha(H[U_j])=1$ and $J_j=C_1$,
it follows from \eqref{eq:lower} that
$m-|I|+1\leq 1+|\partial_H(U_j)\setminus V(C_1)|$.
Thus $|\partial_H(U_j)\setminus V(C_1)|\geq m-|I|>0$.
Let $u\in U_j$ be a vertex with a neighbor in $H-V(C_1)$.
By the definition of $U_j$, $H[A_j]$ has a Hamilton
$(v,u)$-path $P'$ such that $v$ has a neighbor in $H-V(C_1)$.
By the choice of $u$, we also have $v\in U_j$.

Suppose that $U_j\neq A_j$. Orient $P'$ from $v$ to $u$.
Let $y$ be the first vertex of $A_j\setminus U_j$ on $P'$
and let $x$ be its predecessor. Then $x\in U_j$.
Since $H[U_j]$ is complete, $xu\in E(H)$.
Thus $P'-xy+xu$ is a Hamilton $(v,y)$-path of $H[A_j]$.
By the definition of $U_j$, we have $y\in U_j$,
a contradiction. Hence $U_j=A_j$.
By Fact~\ref{fact:path}\textup{(b)}, no vertex of $U_j$
has a neighbor in $J_j-A_j$.
Since $C_1=J_j$ is connected and $U_j=A_j$, we have
$V(C_1)=A_j=U_j\subseteq U_I$.

Let $C$ be the component of $Q$ chosen together with $P_h$.
Since $(P_h,C_1)$ also satisfies \textup{(i)},
it follows from \textup{(ii)} of Section~\ref{sec:pre}
that $b(C)\leq b(C_1)$.
Since $V(C_1)\subseteq U_I$, we have
$b(U_I)\geq b(C_1)\geq b(C)$.
By Fact~\ref{fact:path}\textup{(c)}, we have
$m-b(C)\leq a(C)\leq a(J_h)+|N_{P_h}(C)|$.
It follows from Lemma~\ref{lem:gaps} that
\begin{align*}
   b(U_I)&\geq b(C)\\
         &\geq m-a(J_h)-|N_{P_h}(C)|\\
         &\geq m-a(J_h)-\alpha(J_h)+\alpha(Q)-1\\
         &\geq |I|-p(J_h)+\alpha(Q),
\end{align*}
where the last inequality follows from \eqref{eq:min}.
Since $\alpha(Q)\geq\sum_{i=1}^t\alpha(C_i)
\geq\sum_{i=1}^t p(C_i)=p(J_h)$, we have $b(U_I)\geq |I|$,
which contradicts our assumption that $b(U_I)<|I|$.
\end{proof}

Consider the bipartite graph with bipartition
$(\{1,\ldots,\ell\},S)$.
For each $1\leq i\leq\ell$, a vertex $s\in S$ is adjacent
to $i$ if and only if $s\in N_S(U_i)$.
The neighborhood of $I$ is
$\cup_{i\in I}N_S(U_i)=N_S(U_I)$.
By Claim~\ref{cl:Hall}, we have $b(U_I)\geq |I|$.
Since $I$ was arbitrary, Lemma~\ref{lem:Hall} implies
that there exist distinct vertices $s_1,\ldots,s_\ell$
of $S$ such that $s_i\in N_S(U_i)$ for each
$1\leq i\leq\ell$.

Let $S_0=S\setminus\{s_1,\ldots,s_\ell\}$.
For each endvertex $w$ of some Hamilton path of $H[A_0]$,
we have $b(U(w))\geq\ell+2$ by Claim~\ref{cl:main}.
Since $|S\setminus S_0|=\ell$, we have
\[
   |N_S(U(w))\cap S_0|
   \geq |N_S(U(w))|-\ell
   =b(U(w))-\ell\geq 2.
\]
Let $u_0$ be an endvertex of $P_0$.
Choose $s\in S_0$ with a neighbor $u\in U(u_0)$.
By the definition of $U(u_0)$, $u$ is an endvertex
of a Hamilton path of $H[A_0]$.
Thus we can choose $s'\in S_0\setminus\{s\}$
with a neighbor $v\in U(u)$.
By the definition of $U(u)$, $H[A_0]$ has a Hamilton
$(u,v)$-path.
Add the edges $su$ and $vs'$ to this path to obtain
a Hamilton $(s,s')$-path $T_0$ of $G[A_0\cup\{s,s'\}]$.

For each $1\leq i\leq\ell$, choose a neighbor $u_i$
of $s_i$ in $U_i$.
By the definition of $U_i$ and \eqref{eq:earlier},
choose a Hamilton $(v_i,u_i)$-path of $H[A_i]$ such that
$v_i$ has a neighbor in $A_0\cup\cdots\cup A_{i-1}$.
Here $v_i=u_i$ if $|A_i|=1$.
For each $1\leq i\leq\ell$, add to $T_0$ the chosen
Hamilton $(v_i,u_i)$-path of $H[A_i]$, the edge $u_is_i$
and an edge from $v_i$ to a vertex of
$A_0\cup\cdots\cup A_{i-1}$.
Finally, add one edge from each vertex of $S_0\setminus\{s,s'\}$
to a neighbor in $H$.
Let $T$ be the resulting spanning subgraph of $G$.

Note that $T$ has exactly one edge between $A_i$ and
$A_0\cup\cdots\cup A_{i-1}$ for each $1\leq i\leq\ell$.
Since $T[A_i]$ is a path for each $0\leq i\leq\ell$,
$T-S$ is a tree.
By construction, every vertex of $S$ has degree one in $T$
and every vertex of $H$ has degree at least two in $T$.
Thus $T$ is a spanning tree of $G$ with $L(T)=S$.
\end{proof}

\begin{proof}[\normalfont\bfseries Proof of Theorem~\ref{thm:main}]
Let $S$ be an arbitrary $k$-element subset of $V(G)$ and let $I$
be a maximum independent set of $G-S$.
Since $G-S$ is an induced subgraph of $G$, $I$ is also
an independent set of $G$. Hence
\[
   \alpha(G-S)=|I|\leq\alpha(G)\leq m-1.
\]
By Theorem~\ref{thm:fixed}, $G$ is $S$-leaf-connected.
Since $S$ is arbitrary, $G$ is $k$-leaf-connected.
\end{proof}

\vspace{5mm}
\noindent
{\bf Declaration of competing interest}
\vspace{3mm}

The authors declare that they have no known competing financial interests or
personal relationships that could have appeared to influence the work reported in this paper.

\vspace{5mm}
\noindent
{\bf Data availability}
\vspace{3mm}

No data was used for the research described in the article.

\end{document}